\documentclass[11pt]{article}
\usepackage[english]{babel}
\usepackage[letterpaper,twoside,margin=1in]{geometry}
\usepackage{parskip}
\usepackage{enumerate}
\usepackage{amsmath}
\usepackage{amssymb}
\usepackage{amsfonts}
\usepackage{fancyhdr}
\usepackage{amsthm}
\usepackage{amsfonts}
\usepackage{tikz}
\usepackage[pdftex,dvipsnames]{xcolor}  
\usepackage{graphicx}
\usepackage{subcaption}
\usepackage{array}
\allowdisplaybreaks
\usepackage[backref=page]{hyperref}
\hypersetup{
    colorlinks=true,
    linkcolor=blue,
    citecolor=red,
    filecolor=magenta,      
    urlcolor=cyan,
    pdftitle={Overleaf Example},
    pdfpagemode=FullScreen,
    }
\usepackage{todonotes}
\usepackage{tikz-cd}
\usepackage{enumitem}
\setlist{nolistsep,leftmargin=*}
\usepackage{romannum}
\usepackage{xargs} 
\usepackage{theoremref}
\usepackage[toc]{appendix}
\usepackage{titling}
\predate{}
\postdate{}

\newtheorem{theorem}{Theorem}[section]
\newtheorem{corollary}[theorem]{Corollary}
\newtheorem{lemma}[theorem]{Lemma}
\newtheorem{proposition}[theorem]{Proposition}
\theoremstyle{definition}
\newtheorem{definition}[theorem]{Definition}
\newtheorem{example}[theorem]{Example}
\newtheorem{remark}[theorem]{Remark}

\newcommandx{\change}[2][1=]{\todo[linecolor=blue,backgroundcolor=blue!25,bordercolor=blue,#1]{#2}}
\newcommandx{\info}[2][1=]{\todo[linecolor=OliveGreen,backgroundcolor=OliveGreen!25,bordercolor=OliveGreen,#1]{#2}}
\newcommandx{\improvement}[2][1=]{\todo[linecolor=Plum,backgroundcolor=Plum!25,bordercolor=Plum,#1]{#2}}
\newcommandx{\thiswillnotshow}[2][1=]{\todo[disable,#1]{#2}}

\newcommand\norm[1]{\lVert#1\rVert}

\newcommand{\U}{\mathcal{U}}
\newcommand{\h}{\mathcal{H}}
\newcommand{\R}{\mathbb{R}}
\newcommand{\Z}{\mathbb{Z}}
\newcommand{\N}{\mathbb{N}}
\newcommand{\C}{\mathbb{C}}

\title{A Geometric Approach to Property (T) for Elementary Chevalley Groups of Type C}
\author{Gargi Biswas}
\date{}
\begin{document}

\maketitle
\pagenumbering{arabic}

\begin{abstract}
    We give a cohomological and geometric approach to Kazhdan’s property (T) for elementary Chevalley groups $E(C_n,R)$, where $R$ is a locally compact Hausdorff commutative ring with identity such that its additive group $(R,+)$ is compactly generated and $2\in R^\times$. Assuming that property (T) fails for infinitely many $n$, we construct non-trivial harmonic cocycles whose associated invariant positive semidefinite forms on the augmentation ideals induce a length function on the direct limit $G=\lim\limits_{\longrightarrow} E(C_n,R)$. Using the Chevalley commutator relations and the combinatorics of root supports, we derive geometric constraints on this length function that lead to a contradiction. This yields a new proof that $E(C_n,R)$ has property (T) for all sufficiently large $n$.
\end{abstract}


\section{Introduction}

Kazhdan's property $(T)$ is a rigidity property of locally compact
groups, introduced by Kazhdan in his study of lattices in semisimple
Lie groups in \cite{kazdan1967connection}. A locally compact group $G$ has property $(T)$ if every
unitary representation $\pi\colon G\to\mathcal U(\mathcal H)$ that has
almost invariant unit vectors has a non-zero invariant vector.
Equivalently, for a second-countable locally compact group, property
$(T)$ can be characterized by the vanishing of $H^1(G,\pi)$,
the first cohomology group of $G$ with coefficients in $\pi$.
This cohomological viewpoint is a powerful tool for studying
property $(T)$ in families of groups whose algebraic structure varies
with a parameter. We will use Shalom’s characterisation of property (T) (see \cite{shalom2000rigidity}) in terms of the vanishing of reduced first cohomology, $\overline{H}^1(G,\pi)$.

A fundamental class of examples of groups with property (T) is provided by lattices in higher-rank
semisimple Lie groups and by arithmetic groups such as
$\mathrm{SL}_n(\mathbb Z)$, for $n\geqslant 3$. The theory of Chevalley
groups extends this setting from fields to more general rings. Given
a reduced root system $\Phi$ and a commutative unital ring $R$, the
elementary Chevalley group $E(\Phi,R)$ is generated by its root
elements
\[
x_\alpha(t),\qquad \alpha\in\Phi,\quad t\in R,
\]
which satisfy the Chevalley commutator relations. Thus, the geometry
of the root system $\Phi$ controls important aspects of the algebraic
structure of $E(\Phi,R)$. In particular, when $\Phi$ belongs to a
classical family of increasing rank, the interaction between its root
subgroups provides a natural setting in which to investigate
property $(T)$.

Several approaches to property $(T)$ for groups generated by root
subgroups are already known. Relative property $(T)$ for suitable
pairs, together with structural generation results, has been used to
establish property $(T)$ for broad classes of elementary and
Steinberg groups. In particular, in \cite{ershov2017property}, Ershov, Jaikin-Zapirain, and
Kassabov developed criteria for property $(T)$ for groups graded by
root systems. In \cite{ershov2010property}, Ershov--Jaikin-Zapirain proved property (T) for universal noncommutative lattices using subspace arrangements. In \cite{kaluba2024kazhdan}, Kaluba--Kielak provide explicit computation of Kazhdan constants for symplectic groups over the integers using root systems. These results demonstrate the importance of the
combinatorics of $\Phi$ and the relations among its root subgroups.
The purpose of the present work is to study property $(T)$ from a
complementary geometric perspective, adapting ideas from a proof of
property $(T)$ for high-rank automorphism groups of free groups due
to Nitsche \cite{nitsche2026computer}. Recently, in \cite{fournier2026higher}, Sauer and Schesler established property (T) for higher Brin-Thompson groups, $\mathrm{Aut}(F_n)$ and $EL_n(R)$ for a finitely generated associative unital ring $R$ using methods similar to those of Nitsche. The present work arose from an independent investigation of the ideas underlying Nitsche’s proof. 

The geometric approach is based on the relationship between
$1$-cocycles, conditionally negative definite functions and
Hilbert-space geometry. If $b\colon G\to\mathcal H$ is a $1$-cocycle
associated with a unitary representation $\pi$, then
\[
\psi(g)=\|b(g)\|^2
\]
is a conditionally negative definite function on $G$. Conversely,
such functions give rise to affine isometric actions on Hilbert
spaces and hence to cocycles. To prove property $(T)$, one may therefore seek to show that
every such cocycle is bounded. In the setting considered here, the
proof uses invariant positive semidefinite forms on an augmentation
ideal and the Hilbert space obtained by quotienting out the null
space of the associated form and completing. The resulting length
function
\[
\ell(g)=\|1-g\|^2
\]
encodes geometric information about the group in terms of the
algebraic relations among its generators. This idea is due to Nitsche.

The key point is to exploit the root-system structure to constrain
this length function. The support of an element with respect to the
root subgroups interacts with the combinatorics of $\Phi$, while
identities arising from the Hilbert-space norm impose additional
restrictions on possible configurations. By considering suitable
words built from root elements and using the resulting geometric
relations, one obtains a contradiction to the existence of an
unbounded cocycle. This strategy is inspired by Nitsche's geometric
proof for high-rank automorphism groups of free groups, but the
relevant combinatorics here arise from root systems and the defining
relations of elementary Chevalley groups. We now state our main theorem.

\begin{theorem}\thlabel{main}
    Let $R$ be a locally compact Hausdorff commutative ring with unit such that $(R,+)$ is compactly generated and $2\in R^\times$. Let $\{\Phi_n\}_{n\in\N}$ be a nested family of root systems of type $C_n$ and let $G_n=E(\Phi_n,R)$ be the elementary Chevalley group over $R$ corresponding to the root system $\Phi_n$. Then all but finitely many of the groups $G_n$ have property (T). 
\end{theorem}

This result is asymptotic: it does not assert property $(T)$ for
every group in the family, but rather that only finitely many members
can fail to have it.

The proof proceeds by contradiction. Assuming that property $(T)$
fails for arbitrarily large $n$, one obtains a sequence of non-trivial
unbounded cocycles. The corresponding positive semidefinite forms
yield a Hilbert space in which the associated length
functions satisfy constraints inherited from the root relations.
The nested structure of the root systems allows these constraints to
be compared across increasing rank. The resulting incompatibility
rules out the assumed sequence of unbounded cocycles and establishes
property $(T)$ for all $G_n$ whenever $n$ is sufficiently large.

This provides a geometric approach to property $(T)$ for elementary
Chevalley groups of increasing classical rank. It emphasizes the role
of root-system combinatorics in controlling Hilbert-space actions and
complements existing methods based on relative property $(T)$ and
group gradings. 

\textbf{AI usage disclosure.} The author used ChatGPT (GPT-6.2) to explore possible proof strategies for \thref{sametype} and \thref{length} and to improve the clarity of the introduction. All mathematical arguments, computations, and final proofs were independently checked and written by the author. The author reviewed and edited the resulting text and takes full responsibility for the content of the manuscript.

\textbf{Acknowledgment.} The author is grateful to Dawid Kielak for many insightful discussions and for helpful comments on a previous draft of the paper. The author was supported by the Mathematical Institute scholarship from the University of Oxford.

\tableofcontents

\section{Preliminaries}
\subsection{Property (T)} Throughout this section, $G$ denotes a second-countable locally compact group. 
\begin{definition}\thlabel{inv vec}
    Let $(\pi,\mathcal{H})$ be a strongly continuous unitary representation of $G$. We say that $(\pi,\h)$ has \emph{almost invariant vectors} if for every compact subset $Q$ of $G$ and $\epsilon >0$, there is $\xi\in \mathcal{H}$ such that
    \[\sup_{x\in Q} \norm{\pi (x)\xi - \xi}<\epsilon \norm{\xi}.\]
    \end{definition}

\begin{definition}
     The group $G$ is said to have \textit{property (T)} if every strongly continuous unitary representation $(\pi,\h)$ of $G$ that has almost invariant vectors also has a non-zero invariant vector. 
\end{definition}

Some important examples of groups with property (T) are higher-rank semisimple Lie groups and their lattices,  and $\mathrm{Aut}(F_n)$ for $n\geqslant4$. However, infinite amenable groups fail to have this property. For more information, see the monograph \cite{bekka2008kazhdan} on property (T) by Bekka, de la Harpe and Valette. We now state an equivalent characterization of property (T) that we will use in this paper. 
\begin{definition}
    Let $(\pi,\h)$ be a strongly continuous unitary representation of $G$.
    \begin{enumerate}
        \item An $1$-\emph{cocycle} with respect to $\pi$ is a continuous map $c\colon G\longrightarrow\h$ (with strong operator topology on $\h$) such that $c(e)=0$ and $c(gh)=c(g)+\pi(g)c(h)$ for every $g,h\in G$.
        \item An $1$-cocycle $b$ for which there exists $\xi\in\h$ such that $b(g)=\pi(g)\xi-\xi$ for every $g\in G$ is called a $1$-\emph{coboundary}.
    \end{enumerate}
\end{definition}
The space of all $1$-cocycles with respect to $\pi$ of $G$, denoted by $Z^1(G,\pi)$, forms a topological real vector space endowed with the topology of uniform convergence on compact subsets. The closure of $B^1(G,\pi)$, the set of all $1$-coboundaries of $G$, is a closed subspace of $Z^1(G,\pi)$.
\begin{definition}
    The \emph{reduced $1$-cohomology group} of $G$ with coefficients in $\pi$ is the quotient vector space \[\overline{H}^1(G,\pi):=Z^1(G,\pi)/\overline{B^1(G,\pi)}.\]
\end{definition}

\begin{theorem}\cite[Theorem 0.2 and Theorem 6.1]{shalom2000rigidity}
    Let $G$ be a locally compact compactly generated group. Then $G$ has property (T) if and only if the reduced $1$-cohomology group of $G$ with coefficients in $\pi$, $\overline{H}^1(G,\pi)$, vanishes for every strongly continuous unitary representation $\pi$ of $G$.
\end{theorem}
\begin{remark}\thlabel{geometric interpreation of shalom}
    Let $\mu$ be a compactly supported symmetric probability measure on $G$ such that the support of $\mu$ generates $G$. Given a strongly continuous unitary representation $\pi\colon G\longrightarrow\U(\h)$, a cocycle $c\colon G\longrightarrow\h$ is called $\mu$-\emph{harmonic} if \[\int_Gc(x)d\mu(x)=0.\] Shalom's theorem says that $G$ does not have property (T) if and only if there exists a non-trivial $\mu$-harmonic cocycle $c$ on $G$. 
\end{remark}
Now consider the algebra of compactly supported real-valued continuous functions on $G$, denoted by $C_c(G)$. This is an algebra under convolution, denoted by $*$, and defined by \[(f*g)(t)=\int_Gf(s)g(s^{-1}t)dm(s),\] where $m$ is the left Haar measure on $G$. This is an involutive algebra with respect to the involution \[f^*(t)=\overline{f(t^{-1})}\Delta(t^{-1}),\] where $\Delta\colon G\longrightarrow(\R_{>0},\cdot)$ is the modular function on $G$ that measures how much the right Haar measure deviates from the left Haar measure. We can also define a norm on $C_c(G)$ by \[\norm{f}_1:=\int_G \lvert f(s)\rvert dm(s).\]
 Define the \emph{augmentation ideal} $I(G)$ of $C_c(G)$ as the set of absolutely integrable functions whose integral over $G$ vanishes, i.e. \[I(G):=\{f\in C_c(G)\mid \int_G f(s)dm(s)=0\}.\] 
 Now, given a $\mu$-harmonic cocycle $c\colon G\longrightarrow\h$, define \[c(f):=\int_G f(s)c(s)dm(s),\] for any $f\in I(G)$. This is a Bochner integral in the Hilbert space $\h$. We note that for a group $G$ without property (T), any non-trivial cocycle $c$ may be unbounded. But since $f\in I(G)$ has compact support and $c$, being continuous, is bounded on compact sets of $G$, we can conclude that \[\norm{c(f)}\leq \int_G \lvert f(s)\rvert\norm{c(s)}dm(s)<\infty.\]

We now define a positive semidefinite bilinear form $\langle\cdot,\cdot\rangle_c$ on $I(G)$ by \[\langle f,g\rangle_c:=\langle c(f),c(g)\rangle_\h=\big\langle \int_G f(s)c(s)dm(s),\int_G g(t)c(t)dm(t)\big\rangle_\h\] for any $f,g\in I(G)$. Clearly, it is positive semidefinite by properties of the norm, and non-trivial if $c$ is non-trivial. Moreover, if we define the left multiplication action of $G$ on $I(G)$ by $L_xf(s)=f(x^{-1}s)$ for any $x,s\in G$ and $f\in I(G)$, then the bilinear form defined above is invariant under this action. This is because for every $x\in G$ and $f,g\in I(G)$, we have: 

\begin{align*}
    \langle L_xf,L_xg\rangle_c & = \Big\langle \int_G L_xf(s)c(s)dm(s),\int_G L_xg(t)c(t)dm(t)\Big\rangle_\h\\
    & = \Big\langle \int_G f(x^{-1}s)c(s)dm(s),\int_G g(x^{-1}t)c(t)dm(t)\Big\rangle_\h\\
    & = \Big\langle \int_G f(u)c(xu)dm(xu),\int_G g(v)c(xv)dm(xv)\Big\rangle_\h\\
    & = \Big\langle \int_G f(u)\big(c(x)+\pi(x)c(u)\big)dm(u),\int_G g(v)\big(c(x)+\pi(x)c(v)\big)dm(v)\Big\rangle_\h\\
    & = \Big\langle c(x)\int_G f(u)dm(u)+\pi(x)\int_G f(u)c(u)dm(u),c(x)\int_G g(v)dm(v)+\pi(x)\int_G g(v)c(v)dm(v)\Big\rangle_\h\\
    & = \Big\langle \pi(x)\int_G f(u)c(u)dm(u),\pi(x)\int_G g(v)c(v)dm(v)\Big\rangle_\h\\
    & = \Big\langle \int_G f(u)c(u)dm(u),\int_G g(v)c(v)dm(v)\Big\rangle_\h\\
    & = \langle f,g\rangle_c.
\end{align*}

\begin{remark}
    Interchanging the inner product and integration, we can write: \[\langle f,g\rangle_c=\Big\langle \int_G f(s)c(s)dm(s),\int_G g(t)c(t)dm(t)\Big\rangle_\h=\int_G\int_Gf(s)\overline{g(t)}\langle c(s),c(t)\rangle_\h dm(s)dm(t).\] If we define $K(s,t):=\langle c(s),c(t)\rangle_\h$, then it can be thought of as an analytic version of the Gram matrix formula for the set of vectors $\{c(s)\}_{s\in G}$. Observe that for fixed $s,t\in G$, the functions $K(s,\cdot),K(\cdot,t):G\longrightarrow\C$ have zero $\mu$-mean i.e. $\int_GK(s,t)d\mu(s)=\int_GK(s,t)d\mu(t)=0.$
\end{remark}

\subsection{Root Systems}
Root systems and Lie algebras have been extensively studied for over a century, and they constitute one of the most intriguing areas of mathematics. We recall the basic definitions and properties of root systems needed in the subsequent sections. For a more comprehensive treatment, we refer the reader to the classical texts \cite{humphreys2012introduction}, \cite{carter1989simple} and \cite{bourbaki2002lie}.

Let $V$ be a Euclidean space endowed with a bilinear form $(\cdot,\cdot)$. For every $\alpha\in V$, define $H_\alpha$ to be the hyperplane orthogonal to $\alpha$, i.e. \[H_\alpha=\{\beta\in V:(\alpha,\beta)=0\},\] and let $w_\alpha$ be the reflection in the hyperplane $H_\alpha$. Explicitly, for $\beta\in V$, \[w_\alpha(\beta)=\beta-\frac{2(\beta,\alpha)}{(\alpha,\alpha)}\alpha.\] Note that $w_\alpha(\alpha)=-\alpha, w_\alpha(\beta)=\beta$ for any root $\beta$ with $(\alpha,\beta)=0$ and $w_\alpha^2=\mathrm{Id}$. Let us also define \[\langle\beta,\alpha\rangle:=\frac{2(\beta,\alpha)}{(\alpha,\alpha)}\] for notational convenience. Observe that $\langle\cdot,\cdot\rangle$ is not a bilinear form on $V$, since it is linear only in the first argument. Now we define what a root system is.

\begin{definition}
   A finite subset $\Phi$ of $V$ is called a \emph{root system} in $V$ if:\begin{enumerate}[label=(\roman*)]
        \item $\Phi$ consists of non-zero vectors and spans $V$,
        \item if $\alpha,\lambda\alpha\in\Phi$, then $\lambda\in\{\pm1\}$,
        \item \emph{(Symmetry)} if $\alpha,\beta\in \Phi$, then $w_\alpha(\beta)\in\Phi$,
        \item \emph{(Integrality)} if $\alpha,\beta\in \Phi$, then $\langle\alpha,\beta\rangle\in \Z$.
        \end{enumerate}
    The elements of $\Phi$ are called \emph{roots}.
\end{definition}
\begin{definition}
    The \textit{Weyl group} $W$ of a root system $\Phi$ is the group generated by reflections $w_\alpha$ under composition. Explicitly, \[W=\langle w_\alpha\mid\alpha\in\Phi\rangle.\]Since $\Phi$ is finite and spans $V$, it is easy to see that $W(\Phi)$ is a subgroup of the permutation group of $\Phi$. In particular, $W(\Phi)$ is finite.
\end{definition}

\begin{definition}
    Since $\Phi$ spans $V$ by definition, $\mathrm{dim}_\R V$ is an invariant of $\Phi$. It is known as the \textit{rank of $\Phi$} and is denoted by $\mathrm{rk}(\Phi)$.
\end{definition}
\begin{definition}
    A root system $\Phi$ is called \emph{reducible} if there exists $\Phi_1,\Phi_2\subseteq\Phi$ such that $\Phi_1\sqcup\Phi_2=\Phi$ and $\mathrm{span}(\Phi_1)\oplus\mathrm{span}(\Phi_2)=\mathrm{span}(\Phi)$. A root system which is not reducible is called \emph{irreducible}.
    
\end{definition}
Now we define the \emph{basis} of a root system. 
\begin{definition}
    A subset $\Delta\subseteq \Phi$ is called a \emph{simple root system} if the following conditions holds:
    \begin{enumerate}
        \item $\Delta$ is a basis for $\mathrm{span}\,\Phi$,
        \item every $\beta\in\Phi$ can be written as $\beta=\sum t_\alpha\alpha$ with $\alpha\in\Delta$ and either $t_\alpha\in\Z_{\geq0}$ or $t_\alpha\in\Z_{\leq0}$ for all $\alpha\in\Delta$ appearing in the sum.
    \end{enumerate}
    The elements of $\Delta$ are called \emph{simple roots}. Note that $\Delta$ is not unique. We will work with the standard choices commonly used in the literature.
\end{definition}
 
\begin{definition}
    Given a set of simple roots $\Delta$, define \emph{positive roots} $\Phi^+$ with respect to $\Delta$ as the set of all those elements $\beta=\sum\limits_{\alpha\in\Delta}k_\alpha\alpha\in\Phi$ such that $k_\alpha\geq 0$ for each $\alpha$. 
\end{definition}
Similarly, we can define the set of \emph{negative} roots $\Phi^-$. Clearly, $\Phi=\Phi^+\sqcup\Phi^-$.

\begin{example}\thlabel{exroot}
The standard examples of root systems of rank $n$ are of types $A_n, B_n, C_n, D_n$. We give details of type $A_n$ and $C_n$ root systems here. Let $\{e_1,\dots,e_n\}$ be the mutually orthogonal basis vectors of $\mathbb{Q}^n$.
\begin{enumerate}[label=(\roman*)]
    \item \textit{Type $A_n$}: Let $V$ be the subspace of $\mathbb{Q}^{n+1}$ orthogonal to the vector $\sum\limits_{i=1}^{n+1}e_i$. Then \[\Phi(A_n)=\{ e_i- e_j\mid 1\leq i \neq j\leq n+1\}.\] For each $i,j\in\{1,\cdots, n+1\}$, note that $(e_i-e_j,e_i-e_j)=2$. Hence each root has length $\sqrt{2}$. Such root systems are known as \emph{simply laced}. The simple and positive roots of $\Phi(A_n)$ are, respectively, \[\Delta(A_n)=\{e_i-e_{i+1}\mid1\leq i\leq n\}\,\,\textrm{and}\,\, \Phi^+(A_n)=\{e_i-e_j\mid 1\leq i<j\leq n+1\}.\]

    \item \textit{Type $C_n$}: Let $V$ be $\mathbb{Q}^n$. The root system of type $C_n$ can be realized inside $\mathbb{Q}^n$ as the set \[\Phi(C_n)=\{\pm e_i\pm e_j:1\leqslant i<j\leqslant n\}\cup\{\pm 2e_i:1\leqslant i\leqslant n\}.\]  The two types of roots are: \begin{enumerate}
        \item \emph{long roots} of length 2: $\pm 2e_i$ for $1\leqslant i\leqslant n$,
        \item \emph{short roots} of length $\sqrt{2}$: $\pm e_i\pm e_j$ with $i\neq j$.
             
    \end{enumerate}
     The simple and positive roots of $\Phi(C_n)$ are respectively: \begin{align*}
    \Delta(C_n)&=\{e_i-e_{i+1}\mid1\leq i\leq n-1\}\cup\{2e_n\},\\
     \Phi^+(C_n)&=\{e_i\pm e_j\mid 1\leq i<j\leq n\}\cup\{2e_i\mid1\leq i\leq n\}.
     \end{align*}

\end{enumerate}
\end{example}

\begin{figure}[ht]
\centering

\begin{subfigure}{0.45\textwidth}
    \centering
\begin{tikzpicture}[scale=2]

\coordinate (a) at (1,0);
\coordinate (b) at (-0.5,0.866);
\coordinate (c) at (0.5,0.866);

\foreach \x/\y in {
1/0,
0.5/0.866,
-0.5/0.866,
-1/0,
-0.5/-0.866,
0.5/-0.866}
{
    \draw[black,thick,->] (0,0)--(\x,\y);
}

\node[right] at (a) {$\alpha=e_1-e_2$};
\node[above left] at (b) {$\beta=e_2-e_3$};
\node[above right] at (c) {$\alpha+\beta$};

\end{tikzpicture}
\caption{$A_2$ root system}
\end{subfigure}
\hfill
\begin{subfigure}{0.45\textwidth}
    \centering
\begin{tikzpicture}[scale=1]

\foreach \x/\y in {
2/0,
-2/0,
0/2,
0/-2}
{
    \draw[black,thick,->] (0,0)--(\x,\y);
}

\foreach \x/\y in {
1/1,
-1/1,
-1/-1,
1/-1}
{
    \draw[black,thick,->] (0,0)--(\x,\y);
}

\coordinate (a) at (0,2);
\coordinate (b) at (1,-1);
\coordinate (c) at (2,0);
\coordinate (d) at (1,1);

\node[above] at (a) {$\alpha=2e_2$};
\node[below right] at (b) {$\beta=e_1-e_2$};
\node[right] at (c) {$\alpha+2\beta$};
\node[above right] at (d) {$\alpha+\beta$};

\end{tikzpicture}
\caption{$C_2$ root system}
\end{subfigure}
\caption{Simple and positive roots in root systems of types $A_2$ and $C_2$.}
\end{figure}
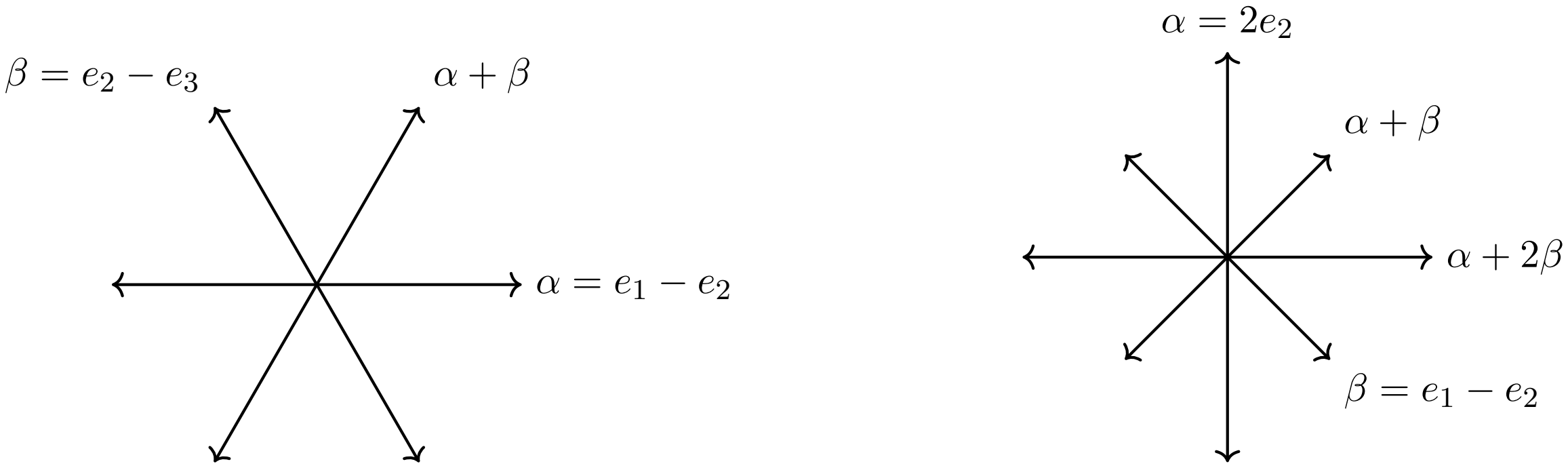

\begin{definition}
    Given two non-proportional roots $\alpha$ and $\beta$, the set of roots of the form $\alpha+k\beta$ for $k\in\Z$ is called the \emph{$\beta$-string through $\alpha$}. 
\end{definition}
\begin{remark}
    It can be shown that if $p,q$ are the largest non-negative integers such that \[\alpha-p\beta,\alpha+q\beta\in\Phi,\] then $\alpha+k\beta\in\Phi$ for all $-p\leq k\leq q$. In other words, the string of roots is unbroken. Moreover, it can also be shown that the maximum length of any such string is 4.
    \end{remark}

\begin{example}\thlabel{rootstring}
    \begin{enumerate}[label=(\roman*)]
        \item For $\Phi(A_n)$, the maximum length of a root string is 2. This is because if $\alpha=e_i-e_j,\beta=e_k-e_l$ and $\{i,j\}\cap\{k,l\}=\emptyset$, then clearly neither $\alpha+\beta$ nor $\alpha-\beta$ is a root. If $i=k$ or $i=l$, then either $\alpha-\beta$ or $\alpha+\beta$ is a root. So, for any choice of $\alpha$ and $\beta$, the only possible $\beta$-root strings through $\alpha$ are $\{\alpha\},\{\alpha,\alpha+\beta\},\{\alpha,\alpha-\beta\}.$
        \item For $C_n$, the maximum length of a root string is 3. This is because:
        \begin{enumerate}
            \item If both are short roots, then the situation is similar to that for a root system of type $A_n$ and the maximum length of a root string is 2.
            \item If both are long roots, then $\{\alpha\}$ is the only $\beta$-root string through $\alpha$.
            \item If $\alpha=\pm e_i\pm e_j,\beta=\pm 2e_k$ and $k=i$ or $k=j$, then either $\{\alpha,\alpha+\beta\}$ or $\{\alpha-\beta,\alpha\}$ are the only possible root strings.
            \item If $\alpha=\pm 2e_k, \beta=\pm e_i\pm e_j,$ and $k=i$ or $k=j$, then the possible root strings are $\{\alpha,\alpha+\beta,\alpha+2\beta\}$ or $\{\alpha-2\beta,\alpha-\beta,\alpha\}$
        \end{enumerate}
    \end{enumerate}
\end{example}  

The above computations of root strings will be useful in the next section, where we discuss the commutator relations in Chevalley groups.

\subsection{Chevalley Groups over Commutative Rings}

For the rest of this article, let us assume that $R$ is a locally compact Hausdorff commutative ring with unit. We further assume that $(R,+)$ is compactly generated and $2\in R^\times$. We will now discuss the construction of (elementary) Chevalley groups over $R$. We will mention only as much as we need for the purpose of this paper. The reader is requested to refer to \cite{stein1971generators} and \cite{vavilov1996chevalley} for more details.

Let $\mathfrak{g}$ be a semisimple Lie algebra with Lie bracket $[\cdot,\cdot]$ and let
$\Phi$ be its root system with respect to a Cartan subalgebra $\mathfrak{h}$. The Lie algebra $\mathfrak{g}$ admits the root space decomposition \[\mathfrak{g}=\mathfrak{h}\oplus_{\alpha\in\Phi}\mathfrak{g}_\alpha,\] where $\mathfrak{g}_\alpha$ are one-dimensional root subspaces invariant with respect to $\mathfrak{h}$. By an abuse of notation, for each root $\alpha$ define a linear functional $\alpha\colon \mathfrak{h}\longrightarrow R$ such that $[h,e_\alpha]=\alpha(h)e_\alpha$ for every $h\in \mathfrak{h},e_\alpha\in\mathfrak{g}_\alpha$. Let $\Phi^+,\Phi^-$ and $\Delta$ be the sets of positive, negative and simple roots respectively. A choice of non-zero $e_\beta\in\mathfrak{g}_\beta$ uniquely determines $e_{-\beta}\in\mathfrak{g}_{-\beta}$ for $\beta\in\Phi^+$, such that $[e_\beta,e_{-\beta}]=h_{-\beta}$ where $h_\alpha=\frac{2\alpha}{(\alpha,\alpha)}\in\mathfrak{h}$ for any $\alpha\in\Phi$. Then we can define the \emph{Chevalley basis} for $\mathfrak{g}$ as the set \[\{h_\alpha:\alpha\in\Delta\}\cup\{e_\beta:\beta\in\Phi\}\] where $\beta\in\Phi$ is a non-zero root. They satisfy the following properties: 
\begin{align*}
    [h_\alpha,e_\beta] &= \langle\beta,\alpha\rangle e_\beta,\\
    [h_{\alpha_i},h_{\alpha_j}] &= 0,\\
    [e_\alpha,e_{-\alpha}] &= h_\alpha,\\
    [e_\alpha,e_\beta] &= 0 \,\,\textrm{if}\,\,\alpha+\beta\notin\{0\}\cup\Phi, \\
    [e_\alpha,e_\beta] &= N_{\alpha\beta}e_{\alpha+\beta}\,\,\textrm{if}\,\,\alpha+\beta\in\Phi,
\end{align*}
where $N_{\alpha\beta}$ are called \emph{structure constants.} If $\beta-p\alpha,\cdots,\beta+q\alpha$ is the $\alpha$-string through $\beta$, then we can choose $N_{\alpha\beta}=\pm(p+1)$. By the discussion in the preceding section, $N_{\alpha\beta}\in\{\pm1, \pm2\}$. It can also be $\pm3$ in case of different root system where roots of three different lengths exist (see \cite{carter1989simple}).

Let $\mathfrak{g}_\mathbb{Z}$ be the integral span of a Chevalley basis of $\mathfrak{g}$ and define the \emph{Chevalley algebra} $\mathfrak{g}_R=\mathfrak{g}_\mathbb{Z}\otimes_\Z R$. Let $\pi\colon{\mathfrak{g}\longrightarrow GL(U)}$ be a finite-dimensional complex representation of $\mathfrak{g}$, and define the free $R$-module $U_R=U_\Z\otimes_\Z R$, where $U_\Z$ is an \emph{admissible $\Z$-form} on the $\mathfrak{g}$-module $U$. By the \emph{Chevalley-Ree theorem} (see \cite[Proposition 3.3.1]{carter1989simple}), it is the $\Z$-lattice contained in $U$ which is invariant with respect to all operators of the form $\frac{1}{m!}\pi(e_\alpha)^m$ with $\alpha\in\Phi,m\in\Z^+$. It can be shown that for $t\in R,\alpha\in \Phi,$ \[x^\pi_\alpha(t)=\exp(t\pi(e_\alpha))\] is an automorphism of $U_R$.
\begin{definition}\thlabel{chevalley}
    The subgroup of $\mathrm{Aut}(W_R)$ generated by all the automorphisms of the form $x_\alpha(t)=x^\pi_\alpha(t)$ is called the \emph{elementary Chevalley group of type $\Phi$ over $R$}, denoted by $E_\pi(\Phi,R)$. In other words, \[E_\pi(\Phi,R)=\langle x_\alpha(t):t\in R,\alpha\in\Phi\rangle.\]
\end{definition}

We next describe how these automorphisms act on the Chevalley basis. Let $\alpha,\beta$ be linearly independent roots. Then
\begin{itemize}
    \item $x_\alpha(t)e_\alpha=e_\alpha$,
    \item $x_\alpha(t)h_\beta=h_\beta-\frac{2(\alpha,\beta)}{(\beta,\beta)}te_\alpha$,
    \item $x_\alpha(t)e_{-\alpha}=e_{-\alpha}+th_\alpha-t^2e_\alpha$,
    \item $x_\alpha(t)e_\beta=\sum_{i=0}^q\pm t^i\binom{p+i}{i}e_{i\alpha+\beta}$.
\end{itemize}

Now we describe the commutator relations in the Chevalley group: for $\alpha\neq\pm\beta$,
\begin{align}
    x_\alpha(s)x_\alpha(t) &= x_\alpha(s+t)\label{addition}\\
    [x_\alpha(s),x_\beta(t)] &= \prod\limits_{i\alpha+j\beta\in\Phi;i,j>0}x_{i\alpha+j\beta}(N_{\alpha,\beta,i,j}s^it^j)\label{commutation}
\end{align} where the product is taken in any given order. Here $N_{\alpha,\beta,i,j}$ are integers, known as \emph{structure constants of the Chevalley group}, that depend on the order of the terms in the product and the roots $\alpha$ and $\beta$, but not on $s$ and $t$. Moreover, $N_{\alpha,\beta,1,1}=N_{\alpha\beta}$, where the latter are the structure constants of the Lie algebra $\mathfrak{g}$. Thus \[[x_\alpha(s),x_\beta(t)]=1\] if $\alpha
+\beta\notin\Phi$ or $\alpha+\beta=0$, and \[[x_\alpha(s),x_\beta(t)]=x_{\alpha+\beta}(N_{\alpha\beta}st)\] if $\alpha+\beta$ is the only integral combination of $\alpha$ and $\beta$ that is in $\Phi$ (which is the case for root systems with all roots of equal length). Once we choose the value of $N_{\alpha\beta}$ for an \emph{extraspecial} pair of roots $\alpha$ and $\beta$, we obtain the structure constants for all other pairs. See section 4.2 of \cite{carter1989simple} for more details.

\begin{example}
    For type $C_n$ root systems, by the above discussion the maximum number of steps in each root string can be $2$, hence $N_{\alpha\beta}\in\{\pm1,\pm2\}$. We write down all the possible commutator relations in this case: for distinct indices $i,j,k$ and $s,t\in R$,
    \begin{align}
        [x_{e_i\pm e_j}(s),x_{-e_i\pm e_k}(t)] & = x_{\pm e_j\pm e_k}(\pm st),\label{1}\\
        [x_{e_i+ e_j}(s),x_{-e_i+e_j}(t)] & = x_{ 2e_j}(\pm 2st),\label{Hgen}\\ 
        [x_{e_i\pm e_j}(s),x_{-2e_i}(t)] & = x_{-e_i\pm e_j}(\pm st)x_{\pm2e_j}(\pm s^2t).\label{2}
    \end{align}
\end{example}

\color{black}
\begin{remark}
    If $\pi$ is the \emph{adjoint representation} on $\mathfrak{gl(g)}$, then the group of automorphisms of the Chevalley algebra $\mathfrak{g}_R$ generated by automorphisms of the form $x^{\mathrm{ad}}_\alpha(t)=\exp(t\cdot\mathrm{ad}e_\alpha)$ for $t\in R,\alpha\in\Phi$ is called the \emph{elementary adjoint Chevalley group of type $\Phi$ over $R$}, denoted by $E_\mathrm{ad}(\Phi,R)$. In other words, \[E_\mathrm{ad}
    (\Phi,R)=\langle x^\mathrm{ad}_\alpha(t):t\in R,\alpha\in\Phi\rangle.\]
\end{remark}
\begin{remark}
    There is a notion of the largest group we can get by using methods and ideas from affine group schemes. It is known simply as the \emph{Chevalley group of type $\Phi$ over $R$}, denoted by $G(\Phi,R)$. It is usually quite hard to understand the structure of $G(\Phi,R)$ since, unlike in the case of $E(\Phi,R)$, explicit generating sets are generally more difficult to describe. It is well known that these two groups coincide when considered over an algebraically closed field. For further reference, see \cite{vavilov1996chevalley} or \cite{bak1981k}.
\end{remark}

\begin{example}
    For $\Phi=C_n$, the simply connected Chevalley group of type $C_n$ over $R$, $G(C_n,R)$ is isomorphic to the \emph{symplectic group} $\mathrm{Sp}_{2n}(R)$. The simply connected elementary Chevalley group $E(C_n,R)$ is denoted by $\mathrm{Ep}_{2n}(R)$. The generators of the latter are given by
    \begin{align*}
        x_{2e_i}(t) & =I+tE_{i,-i},\\
         x_{-2e_i}(t) & =I-tE_{-i,i},\\
         x_{e_i-e_j}(t) & =I+tE_{i,j}-tE_{-j,-i},\\
         x_{-e_i+e_j}(t) & =I-tE_{j,i}+tE_{-i,-j},\\
         x_{e_i+e_j}(t) & =I+tE_{i,-j}+tE_{j,-i},\\
         x_{-e_i-e_j}(t) & =I-tE_{-i,j}-tE_{-j,i}.
    \end{align*} where $E_{i,j}$ is the $2n\times2n$ elementary matrix with 1's in the diagonal and $(i,j)$-th place and where $I$ is the identity matrix.
\end{example}
We end this section with an important proposition. 

\begin{proposition}
    Let $R$ be a locally compact Hausdorff commutative ring with unit such that $(R,+)$ is compactly generated. Then $E(\Phi,R)$ is compactly generated for every finite root system $\Phi$.
\end{proposition}
\begin{proof}
    Let $K\subseteq R$ be a compact subset such that $(R,+)=\langle K\rangle$.  Since by Equation \ref{addition},\[x_\alpha(s+t)=x_\alpha(s)x_\alpha(t)\] for $\alpha\in\Phi$ and $s,t\in R$, we can write:\[x_\alpha(R)=\langle x_\alpha(K)\rangle.\] Moreover, $x_\alpha(K)$ is compact for each $\alpha\in\Phi$ since it is the continuous image of a compact subset. Then by definition, \[E(\Phi,R)=\langle \cup_{\alpha\in\Phi} x_\alpha(K)\rangle.\] Hence the result follows, since a finite union of compact subsets is compact.
\end{proof}
\color{black}

\section{A Construction}
 Let $V$ be a (possibly infinite-dimensional) Euclidean space and $\{\Phi_n\}_{n\in \N}$ be a nested sequence of root systems of type $C_n$ as discussed in \thref{exroot} in $V$. Let $G_n:=E(\Phi_n,R)$ be the elementary Chevalley group over the commutative ring $R$ corresponding to the root system $\Phi_n$ for each $n\in \N$ as in \thref{chevalley}. Then $\{G_n\}_{n\in\N}$ also forms a nested sequence of groups. 

 \subsection{Positive Semidefinite Forms and the Associated Hilbert Space}\label{bilinear}

Suppose that for infinitely many $n\in \N$, the groups $G_n$ do not have property (T). Then, by \thref{geometric interpreation of shalom}, there exist non-trivial harmonic cocycles $c_n\colon G_n\longrightarrow\h_n$ for some Hilbert spaces $\h_n$, and they give rise to non-trivial positive semidefinite bilinear forms $\langle\cdot,\cdot\rangle_n$ on $I(G_n)$ that is invariant under the left $G_n$-action.

Let $G=\lim\limits_{\longrightarrow} G_n, W=\lim\limits_{\longrightarrow} W_n$ and $\Phi=\lim\limits_{\longrightarrow}\Phi_n$ be the direct limits with respect to the corresponding inclusion maps. Let $S_\Phi$ denote the generating set of $G$, i.e. $S_\Phi=\{x_\alpha(t)\mid\alpha\in\Phi, t\in R\}$. Consider the augmentation ideal $I(G)$ inside of $C_c(G)$. Nitsche showed in \cite{nitsche2026computer} that there exists a non-trivial left-invariant positive semidefinite bilinear form $\langle\cdot,\cdot\rangle$ on $I(G)$ that is invariant under the action of $W$ (see Lemma 2 in \cite{nitsche2026computer}). We can moreover normalize it so that $\norm{1-s}=1$ for any $s\in S_\Phi$, where $\langle X,X\rangle=\norm{X}^2$ for $X\in I(G)$. After quotienting $I(G)$ by the kernel of the bilinear form $\langle\cdot,\cdot\rangle$ and completing with respect to the norm $\norm{\cdot}$ obtained from it, we get the Hilbert space \[\h=\overline{I(G)\big/\mathrm{ker}\langle\cdot,\cdot\rangle}.\] Note that elements of the group $G$ embed inside $\h$. Our aim is to investigate the nature of this embedding. With that goal in mind, we define the map \[l\colon G\longrightarrow\R, l(g)=\norm{1-g}^2.\] Clearly, $l(1)=0$ and $l(g^{-1})=l(g)$ for every $g\in G$. It can be thought of as a length function on the group $G$. Moreover for any word $w=s_1\cdots s_n$ where $s_i\in S_\Phi$ for $i=1,\dots,n$, by invariance under the left action of $G$ on $\langle\cdot,\cdot\rangle$ we have 
\begin{align}\label{lengthform}
    \sqrt{l(w)}=\norm{1-s_1\cdots s_n}\leqslant\sum_i\norm{s_1\cdots s_i-s_1\cdots s_{i+1}}=\sum_i\norm{1-s_i}=|w|.
\end{align}Similarly, we can show that $\sqrt{l}$ is sub-additive. This is because for any $g,h\in G$,
\begin{align}\label{subadd}
    \sqrt{l(gh)}=\norm{1-gh}\leqslant\norm{1-g}+\norm{g-gh}=\norm{1-g}+\norm{1-h}=\sqrt{l(g)}+\sqrt{l(h)}.
\end{align}
\subsection{Combinatorics of Root Supports}

Let $G,\Phi,S_\Phi$ be as defined in the previous subsection.

\begin{definition}
    \begin{enumerate}
        \item Fix a set of orthonormal basis vectors $B=\{e_1,e_2,\cdots\}$ in $V$. Let\par $B^{-1}=\{-e_1,-e_2,\cdots\}$. For a root $\alpha\in\Phi$, define the \emph{support} of $\alpha$, denoted by $\mathrm{supp}(\alpha)$, as follows
        \[\mathrm{supp}(\alpha)=\{i:\textrm{coefficient of}\, e_i\,\textrm{in}\,\alpha\,\textrm{is nonzero}\}.\] For each $i\in\mathrm{supp}(\alpha)$, the signed basis vectors $\pm e_i$ are called \emph{places}.
        \item Let $w=\prod\limits_{i=1}^n x_{\alpha_i}(t_i)$ be a word over $S_\Phi$ in $G$. Then the \emph{support} of $w$, denoted by $\mathrm{supp}(w)$, is\[\mathrm{supp}(w)=\bigcup_{i=1}^n\mathrm{supp}(\alpha_i).\]
       
    \end{enumerate}
\end{definition}
\begin{example}
    For $\alpha=e_i-e_j$ and $\beta=-2e_k$, we have $\mathrm{supp}(\alpha)=\{i,j\}, \mathrm{supp}(\beta)=\{k\}$. The places are $\{\pm e_i,\pm e_j\}$ and $\{\pm e_k\}$, respectively. 
\end{example}
\begin{remark}
    By the standard description of classical root systems, note that the roots are of the form $\{\pm e_i\pm e_j\mid 1\leq i<j\leq n\}$. Hence, there exists a canonical choice of ordering the places -- if $i<j$, then $e_i$ occupies the first place and $e_j$ will be at the second place. We will follow this choice throughout the paper.
    \end{remark}
\color{black}
\begin{remark}\thlabel{commute}
    Note that if two elements $x_\alpha(t),x_\beta(s)\in S_\Phi$ have disjoint support (seen as words with single letters), then $[x_\alpha(t),x_\beta(s)]=1$ inside the group. This is because for any $\alpha=\pm e_i\pm e_j$ and $\beta=\pm e_k\pm e_l$ with $\{i,j\}\cap\{k,l\}=\emptyset$, no positive integral combination of $\alpha$ and $\beta$ will be another root in $\Phi$ according to \thref{rootstring}.
\end{remark}

In the light of the above remark, we state the following lemma proved by Nitsche. The following parallelogram-type lemma, due to Nitsche, states that the sums of the lengths corresponding to the two pairs of opposite vertices coincide whenever the relevant subwords have disjoint supports.

 \begin{lemma}\thlabel{parallelogram}
     Let $w,w_1,w_2$ be words over $S_\Phi$ in $G$ with $\mathrm{supp}(w_1)\cap\mathrm{supp}(w_2)=\emptyset$. Then \begin{align}
     & l(w)+l(w_1w_2w)=l(w_1w)+l(w_2w)
     \label{parall1},\\
        & l(w)+l(ww_1w_2)=l(ww_1)+l(ww_2)  \label{parall2}.
    \end{align}
     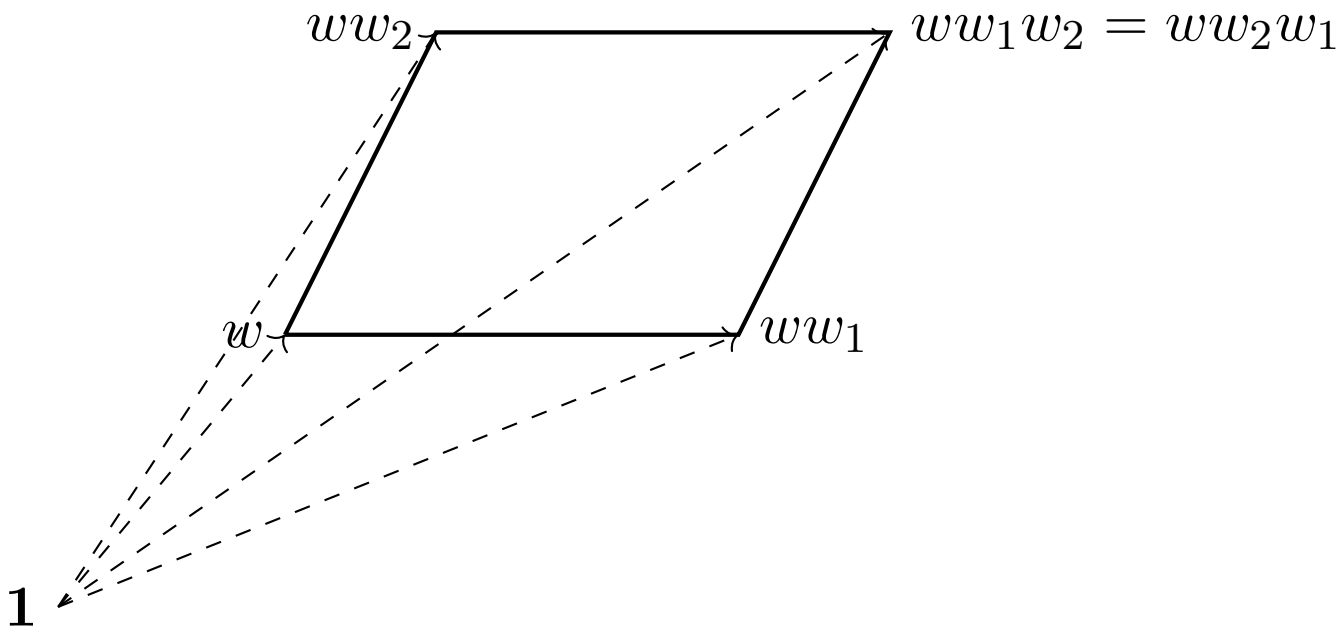
\begin{figure}[ht]
     \centering
     \begin{tikzpicture}
     
         {\draw[thick]
        (0,0) --
        (3,0) --
        (4,2) --
        (1,2) --
        (0,0);}
        
        \foreach \x/\y in {
        0/0,3/0,4/2,1/2}
        {\draw[black,dashed,->] (-1.5,-1.8) -- (\x,\y);}

        \node[left] at (0,0) {$w$};
        \node[right] at (3,0) {$ww_1$};
        \node[right] at (4,2) {$ww_1w_2=ww_2w_1$};
        \node[left] at (1,2) {$ww_2$};
        \node[left] at (-1.5,-1.8) {$\mathbf{1}$};
        
     \end{tikzpicture}
     \caption{Parallelogram type lemma}
     \label{fig:placeholder}
 \end{figure}
 \end{lemma}

The proof of the above lemma follows verbatim from Nitsche's paper. The reader is requested to refer to \cite[Lemma 4]{nitsche2026computer}.

\begin{corollary}\thlabel{perpeq}
    Let $w$ be a word in $G$ such that any two letters occurring in $w$ have mutually disjoint supports. Then $l(w)=|w|$, where $|w|$ is the usual word length of $w$ in $G$.
\end{corollary}

\begin{proof}
    Since the letters in $w$ have mutually disjoint support, we can apply Equations \ref{parall1} and \ref{parall2} repeatedly and the conclusion follows.
\end{proof}

\section{Proof of the Main Theorem}
\subsection{Star-shaped Words}
Our aim is to calculate $l(w)$ for words in $G$. First, we focus on a special class of words.
\begin{definition}
     Let $w=x_{\alpha_i}(t_i)\cdots x_{\alpha_n}(t_n)$ be a word in $G$. We say that $w$ is \emph{star-shaped around $e_i$} if the following conditions holds: \begin{enumerate}
         \item $i\in\mathrm{supp}(\alpha_j)$ for every $1\leqslant j\leqslant n$,
         \item $(\mathrm{supp}(\alpha_p)\setminus\{i\})\cap(\mathrm{supp}(\alpha_q)\setminus\{i\})=\emptyset$ for every distinct $p,q\in\{1,\dots,n\}$,
         
     \end{enumerate}

\end{definition}

\begin{example}
     Consider the word \[w=x_{e_i-e_j}(t)x_{-e_i+e_k}(s)x_{-e_l-e_i}(u)x_{e_m+e_i}(v)x_{-2e_i}(w).\] It is clear that $w$ is star-shaped around $\{i\}$.
\end{example}

Now recall the definition of $W$, the direct limit of Weyl groups $W_n$ from Section 3.1. It is easy to see that $W$ is the Weyl group of $\Phi$, which is the direct limit of the type $C$ root systems $\Phi_n$.
\begin{definition}
   \begin{enumerate}
       \item Let \(W(\Phi)\) be the Weyl group of $\Phi$ acting on $V$ with standard basis \(\{e_1, e_2,\ldots\}\). For a fixed \(i\), define \emph{the stabiliser of a place $\pm e_i$} to be
\[\operatorname{Stab}_{W(\Phi)}(e_i)
=\{w\in W(\Phi):w(e_i)=e_i\}.\]
\item 
Two roots \(\alpha,\beta\in\Phi\) are said to be of the \emph{same type} relative to \(e_i\) if there exists \(w\in\operatorname{Stab}_{W(\Phi)}(e_i)\) such that \(w(\alpha)=\beta\).

\end{enumerate}
 Let $w=\prod\limits_{i=1}^nx_{\alpha_i}(t_i)$ be a star-shaped word around $i$ in $G$. Then, by above definition, two letters in $w$ are of the same type if they are related by $\mathrm{Stab}_{W(\Phi)}( e_i)$. 
\end{definition} 
 
 \begin{example}
     For root systems of type \(C_n\), the short roots involving \(e_i\) form two orbits, represented by \(e_i-e_j\) and \(-e_i+e_j\). The long roots \(2e_i\) and \(-2e_i\) constitute two additional singleton orbits. Hence, there are \emph{four types} in total:
     \begin{align*}
         T_1 & = \{x_{e_i\pm e_j}(t):i\neq j\}\\
         T_2 & = \{x_{-e_i\pm e_j}(t):i\neq j\}\\
         T_3 & = \{x_{2e_i}(t)\}\\
         T_4 & = \{x_{-2e_i}(t)\}.
     \end{align*}
      \end{example}

\begin{remark}
Let $i,j,k$ be distinct indices. From the commutator relations in Equation \ref{1} and Equation \ref{2}, we can easily compute the commutators of any two types of letters as shown in the following table:
     \begin{table}[h]
         \centering

\begin{tabular}{ | m{5em} | m{2cm}| m{2cm} | m{2cm} | m{2cm}|} 
  \hline
 & $x_{e_i\pm e_j}(t)$ & $x_{-e_i\pm e_j}(t)$ & $x_{2e_i}(t)$ & $x_{-2e_i}(t)$ \\ 
  \hline
  $x_{e_i\pm e_k}(s)$ & 1 & $x_{\pm e_j\pm e_k}(st)$ & 1 & $*$\\ 
  \hline
   $x_{-e_i\pm e_k}(s)$ & $x_{\pm e_j\pm e_k}(st)$ & 1 & $*$ & 1\\ 
   \hline
   $x_{2e_i}(s)$ & 1 & $*$ & $1$ & $\bullet$\\
  \hline
  $x_{-2e_i}(s)$ & $*$ & 1 & $\bullet$ & $1$\\
  \hline
\end{tabular}
\caption{Commutator relations between different types of letters.}
    \label{diagram table}
 \end{table}

Here, each $*$ is the group element given in Equation \ref{2}. Now, two exceptional cases arises in the table. Firstly, the $\bullet$'s are elements in the a rank-one subgroup closely related to $\mathrm{SL}_2(R)$ whose occurrence is not well-defined in our setup. Secondly, in a star-shaped word $w$ around $i$ two letters of type $T_3$ or $T_4$ can occur. But by Equation \ref{addition}, we have \[x_{2e_i}(s)x_{2e_i}(t)=x_{2e_i}(s+t),\] for some $s,t\in R$. A similar conclusion holds for type $T_4$ letters. These two phenomena present difficulties for our goal of calculating the length of the words. 
\end{remark}
To bypass the aforementioned problems, we introduce a new definition.
\begin{definition}
    \begin{enumerate}
        \item Let $w$ be a star-shaped word around $i$. The \emph{type profile} of $w$ is a quadruple of non-negative integers $(t_1,t_2,t_3,t_4)$ such that $t_i$ is the number of occurrences of letters of type $T_i$ in $w$ for each $i\in\{1,2,3,4\}$.
        \item A \emph{special star-shaped word} $w$ around $i$ is a star-shaped word in the general sense with type profile $(t_1,t_2,0,0)$ where $t_i\geqslant0$ for each $i\in\{1,2\}$.
    \end{enumerate}
\end{definition}

\begin{remark}
    Let $H$ be the subgroup of $G$ generated by short-root letters, that is,\[H:=\langle x_{\pm e_i\pm e_j}(t):i\neq j, t\in R\rangle.\] From Equation \ref{Hgen}, long-root letters can be generated from commutators of short-root letters only if 2 is an invertible element in $R$. Hence under the assumption that $2\in R^\times$, $H=G$. It therefore suffices to work with special star-shaped words.
\end{remark}

\begin{lemma}\thlabel{pent}
    Let $w$ be a special star-shaped word around $i$. Let $X_1,X_2$ be two letters of the same type in $w$. Then $X_1X_2$ is conjugate to $X_2$ by a group element $\gamma$ such that $\text{supp}(\gamma)=\big(\text{supp}(X_1)\cup\text{supp}(X_2)\big)\setminus\{i\}$.
\end{lemma}
\begin{proof}
    Without loss of generality, assume that both $X_1$ and $X_2$ are of type $T_1$. Say $X_1=x_{e_i+e_j}(s)$ and $X_2=x_{e_i-e_k}(t)$ where $t\in R^\times$. Since $2\in R^\times$, we have at least one choice of such $t$. For $\gamma=x_{e_j+ e_k}(st^{-1})$, we have:
    \[\gamma X_2\gamma^{-1}X_2^{-1}=[\gamma,X_2]=[x_{ e_j+ e_k}(st^{-1}),x_{e_i- e_k}(t)]=x_{e_i+e_j}(s)=X_1.\] Hence the claim holds.
\end{proof}

\begin{remark}\thlabel{ladder}
We observe that such $\gamma$ commutes with every other letter in $w$ by \thref{commute}. Geometrically, this can be visualized as a \emph{$\gamma$-ladder} whose rungs correspond to multiplication by $\gamma$ and we can move up and down freely (below $X_1$ and above $X_2$) using this ladder and land anywhere in the word $w$. 
 \begin{figure}[ht]
     \centering
     \begin{tikzpicture}
     
 \draw[thick]
    (-0.9511,0.3090) --
    (0,1) --
    (0.9511,0.3090);

\draw[thick,dashed,blue]
    (-0.9511,0.3090) --
    (-0.5878,-0.8090);

\draw[thick,dashed,blue]
    (0.9511,0.3090) --
    (0.5878,-0.8090);

\draw[thick,dashed]
    (-0.5878,-0.8090) --
    (0.5878,-0.8090);

{\draw[thick]
    (-0.9511,0.3090) --
    (-1.9022,1) --
    (-2.8533,0.3090) --
    (-3.8044,1) --
    (-4.7555,0.3090) --
    (-5.7066,1);}

{\draw[thick]
    (0.9511,0.3090) --
    (1.9022,1) --
    (2.8533,0.3090) --
    (3.8044,1) --
    (4.7555,0.3090) --
    (5.7066,1);}

\node at (-6.25,1) {$\cdots$};
\node at (6.25,1) {$\cdots$};
\node[below left] at (-5.9,0.5) {$w$};
\node[above left] at (-0.47555,0.6545) {$X_1$};
\node[above right] at (0.47555,0.6545) {$X_2$};
\node[right] at (0.76945,-0.25) {\textcolor{blue}{$\gamma$}};
\node[left] at (-0.76945,-0.25) {\textcolor{blue}{$\gamma^{-1}$}};
\node[below] at (0,-0.8090) {$X_2$};

\draw[thick,blue,->] (-1.55,-0.25) -- (-2.25,-0.25);
\draw[thick,blue,->] (1.25,-0.25) -- (1.95,-0.25);
        
     \end{tikzpicture}
     \caption{$\gamma$-ladders}
     \label{fig:placeholder1}
 \end{figure}
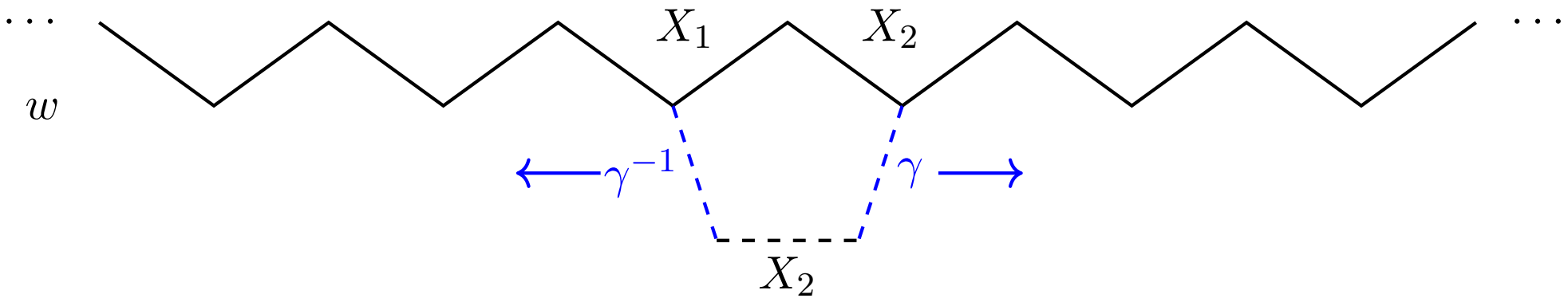
\end{remark}

\subsection{Lengths of Star-shaped Words}

We now introduce a notation that we'll use in our next lemma.
\begin{definition}
    For $k\in\N\cup\{0\}$, we denote a special star-shaped word consisting of $k$ letters of same type by $X^{(k)}$.
\end{definition}

\begin{lemma}\thlabel{k}
    Special star-shaped words consisting of only one type of letter embeds isometrically into $\h$. In other words, for any $k\in\N\cup\{0\}$, we have \begin{equation}\label{eq}
        l(X^{(k)})=k.
    \end{equation}
\end{lemma}
\begin{proof}
    Write $X^{(k)}=w_1X_1X_2w_2$ where $X_1,X_2$ are single letters from $S_\Phi$ and $w_1,w_2$ are words over $S_\Phi$ consisting of letters of the same type as $X_1$ and $X_2$. Let $\gamma\in S_\Phi$ be the letter such that $\gamma^{-1}X_1X_2\gamma=X_2$ as discussed in \thref{ladder} which commutes with every other letter in $X^{(k)}=w_1X_1X_2w_2$. Then
\begin{align*}
        & \big(l(w_1X_1X_2w_2)-l(w_1X_1X_2) \big) - \big(l(w_1X_2w_2)-l(w_1X_2)\big)\\
        = &  \big(l(\underbrace{w_1X_1X_2}_{w}\underbrace{w_2}_{w_2})-l(\underbrace{w_1X_1X_2}_{w}) \big) - \big(l(w_1\gamma X_1X_2\gamma^{-1}w_2)-l(w_1\gamma X_1X_2\gamma^{-1})\big)\\
        \overset{\ref{parall2}}{=} & \big(l(\underbrace{w_1X_1X_2}_{w}\underbrace{\gamma^{-1}}_{w_1}\underbrace{w_2}_{w_2})-l(\underbrace{w_1X_1X_2}_{w}\underbrace{\gamma^{-1}}_{w_1}) \big) - \big(l(w_1\gamma X_1X_2\gamma^{-1}w_2)-l(w_1\gamma X_1X_2\gamma^{-1})\big)\\
        = & \big(l(w_1\gamma X_1X_2\gamma^{-1})-l(w_1X_1X_2\gamma^{-1}) \big) + \big(l(w_1X_1X_2\gamma^{-1}w_2)-l(w_1\gamma X_1X_2\gamma^{-1}w_2)\big)\\
        \overset{\ref{parall1}}{=} & \big(l(\gamma X_1X_2\gamma^{-1})-l(X_1X_2\gamma^{-1}) \big) + \big(l(X_1X_2\gamma^{-1}w_2)-l(\gamma X_1X_2\gamma^{-1}w_2)\big)\\
        = & \big(l(X_1X_2\gamma^{-1}w_2)-l(X_1X_2\gamma^{-1}) \big) - \big(l(\gamma X_1X_2\gamma^{-1}w_2)-l(\gamma X_1X_2\gamma^{-1})\big)\\
        \overset{\ref{parall2}}{=} & \big(l(X_1X_2w_2)-l(X_1X_2) \big) - \big(l(\gamma X_1X_2\gamma^{-1}w_2)-l(\gamma X_1X_2\gamma^{-1})\big)\\
        = & \big(l(X_1X_2w_2)-l(X_1X_2) \big) - \big(l(X_2w_2)-l(X_2)\big)
    \end{align*}
    Thus we have managed to delete the initial segment from each word in the above equation. Now let us assume that $w_2=X^{(1)}$, that is, it is a single letter. Then the above equation becomes\[\big(l(X^{(k)})-l(X^{(k-1)})\big)-\big(l(X^{(k-1)})-l(X^{(k-2)})\big)=\big(l(X^{(3)})-l(X^{(2)}) \big) - \big(l(X^{(2)})-l(X^{(1)})\big)\] Consider the function $f\colon\N\cup\{0\}\longrightarrow\R_{\geqslant0}$ given by $f(k)=l(X^{(k)})$. Note that, by Weyl symmetry, this function is well-defined. This means that the value of $f(k)-2f(k-1)+f(k-2)$ does not depend on $k$. We first claim that $f$ is a polynomial of degree at most 2. This holds because if we consider the operator $\Delta$ on the space of continuous functions on $\N\cup\{0\}$ such that $\Delta f$ is the function given by \[\Delta f(x)=f(x+1)-f(x) \textrm{ for any }x\in\N\cup\{0\},\] then it is a well-known fact that $\Delta f$ is a polynomial of degree $n$ if and only if $f$ is a polynomial of degree $n+1$. Now $f(k)-2f(k-1)+f(k-2)=\Delta\Delta f(k-2)$. Hence $\Delta\Delta f$ is constant if and only if $f$ is a polynomial of degree at most 2. Hence the first claim is established. Let \[f(k)=\lambda_2k^2+\lambda_1k_1+\lambda_0.\] Clearly, $\lambda_2\geqslant0$ since $f(k)\geqslant0$ for every $k\in\N\cup\{0\}$. We claim that $\lambda_2=0$.
    
    To prove this claim, consider the star-shaped word $X^{(2n)}=X_1\cdots X_{2n}$ for some $n\in\N$. Let $\gamma_i,1\leqslant i\leqslant n,$ be the letter arising from the pentagonal relations as discussed in \thref{pent}, i.e. $\gamma_i X_{2i-1}X_{2i}\gamma_i^{-1}=X_{2i}$. Let $\gamma=\prod_{i=1}^n\gamma_i$. Clearly, all the letters occurring in $\gamma$ have mutually disjoint support, hence $l(\gamma)=|\gamma|=n$ by \thref{perpeq}. Moreover, we can move all the $\gamma_i$'s to the left using the $\gamma$-ladder, and $\gamma_i^{-1}$'s to the right by \thref{ladder}. Finally, by triangle inequality and invariance of $l$ under left multiplication and taking inverses, we have
    \begin{align*}
        \sqrt{f(2k)} & = \norm{1-X^{(2k)}}\\
        & = \norm{1-\gamma X^{(k)}\gamma^{-1}}\\
        & \leqslant \norm{1-\gamma}+\norm{\gamma-\gamma X^{(k)}}+\norm{\gamma X^{(k)}-\gamma X^{(k)}\gamma^{-1}}\\
        & = \norm{1-\gamma}+\norm{1-X^{(k)}}+\norm{1-\gamma^{-1}}\\
        & = \sqrt{f(k)}+2\sqrt{k}.
    \end{align*} Then $\sqrt{\frac{f(2k)}{f(k)}}\leqslant1+2\sqrt{\frac{k}{f(k)}}$. If $\lambda_2>0$, then as $k\rightarrow\infty$ the LHS tends to $2$ but the RHS tends to $1$ which contradicts the previous inequality. Thus $f$ is linear: 
    
        \[f(k)=\lambda_1k+\lambda_0=l(X^{(k)})\]
    Putting $k=0$ and $k=1$ in above equation, we get $\lambda_0=0$ and $\lambda_1=1$ by our normalization assumption. Thus $l(X^{(k)})=k.$
    \end{proof}

\begin{lemma}\thlabel{sametype}
    Let $w=w_1X_1X_2w_2$ be a special star-shaped word around $i$ where $w_1,w_2$ are words over $S_\Phi$ and $X_1,X_2\in S_\Phi$ are letters of the same type. Then 
    \begin{align}
        l(w_1X_1X_2w_2)=l(w_1X_1w_2)+1. \label{11}
    \end{align}
\end{lemma}
\begin{proof}
    We will first prove an auxiliary identity. Let $w_1X_1AX_2w_2$ be a special star-shaped word around $i$ and $A,X_1,X_2$ are letters of same type. We will show that\begin{equation}\label{three}
        l(w_1X_1AX_2w_2)-l(w_1AX_2w_2)=l(w_1X_1Aw_2)-l(w_1Aw_2).
    \end{equation} From Table \ref{diagram table}, we know that $A$ and $X_2$ commute. Also, from \thref{ladder} we get $\gamma\in S_\Phi$ such that $\gamma^{-1} X_1A\gamma=A$ and $\gamma$ commutes with every other letter in the word. Hence we get
    
    \begin{align*}
        & l(w_1X_1AX_2w_2)-l(w_1AX_2w_2)\\  
        = & l(\gamma^{-1}w_1X_2Aw_2\gamma)-l(w_1X_2Aw_2)\\
        = & \big(l(\gamma^{-1}w_1X_2Aw_2\gamma)- l(w_1X_2Aw_2\gamma)\big)+\big(l(w_1X_2Aw_2\gamma)-l(w_1X_2Aw_2)\big)\\
        \overset{\ref{parall1}}{=} & \big(l(\gamma^{-1}Aw_2\gamma)-l(Aw_2\gamma)\big)+\big(l(w_1AX_2w_2\gamma)-l(w_1AX_2w_2)\big)\\
        \overset{\ref{parall1},\ref{parall2}}{=} & \big(l(\gamma^{-1}w_1Aw_2\gamma)-l(w_1Aw_2\gamma)\big)+\big(l(w_1A\gamma)-l(w_1A)\big)\\
        \overset{\ref{parall2}}{=} & \big(l(\gamma^{-1}w_1Aw_2\gamma)-l(w_1Aw_2\gamma)\big)+\big(l(w_1Aw_2\gamma)-l(w_1Aw_2)\big)\\
        = & l(w_1X_1Aw_2)-l(w_1Aw_2).
    \end{align*}

    Now fix $w_1$ and $w_2$, seen as parts of a longer special star-shaped word in the above sense. Define the function
    \[f_{w_1,w_2}\colon \N\longrightarrow\R_{\geqslant0}:k\mapsto l(w_1X^{(k)}w_2).\] Here the letters in $X^{(k)}$ are chosen in so that, for fixed $w_1,w_2$, the word $w_1X^{(k)}w_2$ remains a special star-shaped word. Then by Equation \ref{three}, we have \[f_{w_1,w_2}(3)-f_{w_1,w_2}(2)=f_{w_1,w_2}(2)-f_{w_1,w_2}(1).\]Moreover, by repeated application of Equation \ref{three}, we obtain, for every $k\geqslant3$, \[f_{w_1,w_2}(k+1)-f_{w_1,w_2}(k)=f_{w_1,w_2}(2)-f_{w_1,w_2}(1).\]Telescoping gives \[f_{w_1,w_2}(k+1)-f_{w_1,w_2}(1)=\sum_{j=1}^{k}\big(f_{w_1,w_2}(j+1)-f_{w_1,w_2}(j)\big)=k(f_{w_1,w_2}(2)-f_{w_1,w_2}(1)).\]Say $c_{w_1,w_2}=f_{w_1,w_2}(2)-f_{w_1,w_2}(1)$. Note that $c_{w_1,w_2}$ does not depend on $k$. Then we have 
    \begin{align}\label{iterative}
        f_{w_1,w_2}(k+1)=f_{w_1,w_2}(1)+kc_{w_1,w_2}.
    \end{align}    
        We claim that $c_{w_1,w_2}=1.$ Note that it is sufficient to prove this claim, since by setting $k=1$ in the above equation and by Weyl-symmetry, we obtain Equation \ref{11}. Now, recall that $l(X^{(k)})=k$ from \thref{k}. By sub-additivity of the function $\sqrt{l}$ from Equation \ref{subadd}, we get\[\sqrt{f_{w_1.w_2}(k+1)}\leqslant\sqrt{l(w_1)}+\sqrt{k+1}+\sqrt{l(w_2)}.\]Similarly,\[\sqrt{
    k+1}\leqslant\sqrt{l(w_1)}+\sqrt{f_{w_1.w_2}(k+1)}+\sqrt{l(w_2)}.\]Hence \[\big|\sqrt{f_{w_1.w_2}(k+1)}-\sqrt{k+1}\big|\leqslant l(w_1)+l(w_2).\] Now dividing both sides of the above equation by $\sqrt{k+1}$ and letting $k\rightarrow\infty$, we get \[\lim_{k\rightarrow\infty}f_{w_1.w_2}(k+1)=1.\]But dividing both sides of Equation \ref{iterative} by $k$ and letting $k\rightarrow\infty$, we get \[\lim_{k\rightarrow\infty}f_{w_1.w_2}(k+1)=c_{w_1,w_2}.\]This completes the proof.
\end{proof}

\color{black}

\begin{remark}\thlabel{swap}
    Since $\Phi$ is invariant under taking inverses, we can follow the same argument with the word $(w_1X_1X_2w_2)^{-1}=w_2^{-1}X_2^{-1}X_1^{-1}w_1^{-1}$ and ultimately we will get \begin{align}
        l(w_1X_1X_2w_2)=l(w_1X_2w_2)+1.\label{11.1}
    \end{align}  
\end{remark}

The next lemma establishes that, under suitable assumptions on the type profiles of the surrounding subwords, the length function is invariant under interchanging two adjacent letters in a special star-shaped word.
\begin{lemma}\thlabel{type}
     Let $w=w_1XYw_2$ be a special star-shaped word around $i$ where $w_j$ are words in $S_\Phi$ with type profiles $(t_{1,j},t_{2,j},0,0)$ for $j=1,2$, respectively, and $t_{k,j}\geqslant1$ for each $j,k\in\{1,2\}$, and $X,Y\in S_\Phi$. Then \begin{align}\label{com}
         l(w_1XYw_2)=l(w_1YXw_2).
     \end{align}
\end{lemma}

\begin{proof}
    If $X$ and $Y$ are of the same type, then  from Table \ref{diagram table} they commute. So let us assume that $X$ and $Y$ are not of the same type. Take $\{X,Y\}=\{x_{e_i-e_j}(t),x_{e_k-e_i}(s)\}$ for $i,j,k$ distinct and $t,s\in R$.

Set $C=[X,Y]=x_{e_k-e_j}(\pm st)$, and write $w_2=Zw_2'$ where $Z$ is a single letter from $S_\Phi$ and $w_2'$ is a suffix of $w_2$. Note that $[C,w_1]=1$. Since $w$ is special star-shaped, we have two cases to consider. Without loss of generality, let us assume that $Z$ has the same type as $X$. Let $U\in S_\Phi$ be another letter of the same type as $X$ and $Z$ with $\mathrm{supp}(U)\cap(\mathrm{supp}(X)\cup\mathrm{
supp}(Z))=\{i\}$. Then we have $[U,C]=1$ as well. We will use \thref{parallelogram} to delete $w_1$ from the string and introduce $U$ to the string, and then use \thref{sametype} since we have consecutive letters of same type by then: 
\begin{align*}
    l(w_1XYw_2)-l(w_1YXw_2) & = l(\underbrace{w_1}_{w_1}\underbrace{C}_{w_2}\underbrace{YXw_2}_{w})-l(\underbrace{w_1}_{w_1}\underbrace{YXw_2}_{w})\\
    & \overset{\ref{parall1}}{=}l(\underbrace{C}_{w_2}\underbrace{YXw_2}_{w})-l(\underbrace{YXw_2}_{w})\\
    & \overset{\ref{parall2}}{=} l(\underbrace{U}_{w_1}\underbrace{C}_{w_2}\underbrace{YXw_2}_{w})-l(\underbrace{U}_{w_1}\underbrace{YXw_2}_{w})\\
    & = l(\underbrace{U}_{X_1}\underbrace{X}_{X_2}YZw_2')-l(UY\underbrace{X}_{X_1}\underbrace{Z}_{X_2}w_2')\\
    & \overset{\ref{11},\ref{11.1}}{=} l(UYZw_2')+1- l(UYZw_2')-1\\
    & = 0.\qedhere
\end{align*}
\end{proof}
\subsection{Averaging and Isometric Embeddings}
Next, we prove an averaging lemma. 
\begin{lemma}\thlabel{averaginglemma}
    Let $w$ be a special star-shaped word around $i$ and $j$ be an index such that $j\notin \mathrm{supp}(w)$. Then for any $t\in R$, the following holds:
\begin{align}
        & 2\cdot l(w)+2=l(x_{e_i\pm e_j}(t)w)+l(x_{-e_i\pm e_j}(t)w)\label{avg1}\\
        & 2\cdot l(w)+2=l(wx_{e_i\pm e_j}(t))+l(wx_{-e_i\pm e_j}(t))\label{avg2}
        \end{align}
\end{lemma}
\begin{proof} Clearly, it suffices to prove only one of the two equations above. The other one can be deduced by applying the same arguments to $w^{-1}$. We will prove Equation \ref{avg1}.
    First, let us recall the polarization identity. For any $u,v\in\h$, we have
    \[2\langle u,v\rangle=\norm{u}^2+\norm{v}^2-\norm{u-v}^2. \] Taking $u=1-w$ and $v=1-x_{e_i+ e_j}(t)^{-1}$, we get \[2\langle1-w,1-x_{e_i+ e_j}(t)^{-1}\rangle=l(w)+l(x_{e_i+ e_j}(t))-l(x_{e_i+ e_j}(t)w),\] by left-invariance of $\langle\cdot,\cdot\rangle.$ Since the length of a generator is $1$, by repeating the same argument with $1-x_{-e_i+e_j}(t)^{-1}$, we get \[2\big\langle1-w,\big(1-x_{e_i+ e_j}(t)^{-1}\big)+\big(1-x_{-e_i+ e_j}(t)^{-1}\big)\big\rangle=2l(w)+2-l(x_{e_i+ e_j}(t)w)-l(x_{-e_i+ e_j}(t)w).\] Hence it is enough to show that \[\big\langle1-w,\big(1-x_{e_i+ e_j}(t)^{-1}\big)+\big(1-x_{-e_i+ e_j}(t)^{-1}\big)\big\rangle=0.\] Define \begin{align*}
    Q_{ij}^+ & :=\big(1-x_{e_i+ e_j}(t)^{-1}\big)+\big(1-x_{-e_i+ e_j}(t)^{-1}\big),\\
    Q_{ij}^- & :=\big(1-x_{e_i- e_j}(t)^{-1}\big)+\big(1-x_{-e_i- e_j}(t)^{-1}\big),\\
    Q_{ij} & :=Q_{ij}^++Q_{ij}^-.   
    \end{align*} We first prove another lemma.

    \begin{lemma}
        Under the hypothesis of \thref{averaginglemma}, $\langle1-w,Q_{ij}\rangle=0$.
    \end{lemma}
    \begin{proof}
        Let $\{j_1,j_2,\dots\}$ be a set of distinct indices different from $i$. Then clearly by invariance of $\langle\cdot,\cdot\rangle$ under the Weyl group action, $\norm{Q_{ij_r}}^2$ and $\langle Q_{ij_r},Q_{ij_p\rangle}$ are constant for any $r,p\in\{1,2,\dots\}$. Let us write \[A:=\norm{Q_{ij_r}}^2, B:=\langle Q_{ij_r},Q_{ij_p\rangle}.\] Now,
        \begin{align*}
            & 0\leqslant\norm{\sum_{r=1}^kQ_{ij_r}}^2=kA+k(k-1)B\\
            \Rightarrow & 0\leqslant\frac{A}{k}+\Big(1-\frac{1}{k}\Big)B\overset{k\rightarrow\infty}{\longrightarrow}B
        \end{align*}Hence $B\geqslant0$. If we can show that $B\leqslant0$, then $B=0$ and $\norm{\frac{1}{k}\sum_{r=1}^kQ_{ij_r}}^2\overset{k\rightarrow\infty}{\longrightarrow}0$. Moreover, by the Cauchy--Schwarz inequality \[0=\lim_{k\rightarrow\infty}\langle1-w,\frac{1}{k}\sum_{r=1}^kQ_{ij_r}\rangle=\langle1-w,Q_{ij}\rangle,\] for some $j\in\{j_1,j_2,\dots\}$. Here the last equality holds by symmetry. Lastly, $B\leqslant0$ follows from arguments similar to those in \cite[Lemma 2]{nitsche2026computer} adapted to our setting. 
    \end{proof}
    
    Note that since $\langle\cdot,\cdot
    \rangle$ is invariant under the Weyl group action, we have $\langle1-w,Q_{ij}^+\rangle=\langle1-w,Q_{ij}^-\rangle$. Hence, it is enough to even show that $\langle1-w,Q_{ij}\rangle=0$, which we proved in the previous lemma. Hence we are done.
\end{proof}
We are now ready to establish the key lemma used in the proof of the main theorem. The idea is that these special star-shaped words embed isometrically into the infinite-dimensional Hilbert space that we constructed from the augmentation ideal at the beginning of this section.
\begin{lemma}\thlabel{length}
    Let $w$ be a special star-shaped word around $i$ with type profile $(t_1,t_2,0,0)$. Then \[l(w)=t_1+t_2=|w|.\]
\end{lemma}
\begin{proof}
Let $X$ be the last letter of $w$ and $w=w'X$. We will show that \[l(w'X)=l(w')+1,\] and the statement will follow by induction on $|w|$. 

Choose $2k$ pairwise distinct indices $j_1,\dots, j_k,h_1,\dots, h_k\notin\mathrm{supp}(w)$. For each $r\in\{1,\dots,k\}$, independently choose a random sign $\epsilon_r\in\{\pm1\}$ with equal probability and define \[U_r:=x_{\epsilon_re_i\pm e_{j_r}}.\] Similarly, after choosing a random sign $\eta_r\in\{\pm1\}$ for each, define \[V_r:=x_{\eta_re_i\pm e_{h_r}}.\] Let $U=U_1\cdots U_k, V=V_1\cdots V_k$. Then both $Uw'XV$ and $Uw'V$ are special star-shaped words around $i$, where each auxiliary letter in $U$ and $V$ is either of type $T_1$ or $T_2$ with equal probability. After repeated application of Equations \ref{avg1} and \ref{avg2}, we get\begin{align*}
    \mathbb{E}[l(Uw'XV)] & = l(w'X)+2k,\\
    \mathbb{E}[l(Uw'V)] & = l(w')+2k.
\end{align*}Hence $l(w'X)-l(w')=\mathbb{E}[l(Uw'XV)]-\mathbb{E}[l(Uw'V)]$. Note that this equation is independent of the variable $k$ chosen. We say that a special star-shaped word $u$ is  \emph{good} if $u$ contains at least two letters of each of the types $T_1$ and $T_2$, otherwise it is called \emph{bad}. Consider the auxiliary special star-shaped words $U$ and $V$ constructed above. Then for $k\geqslant4$,
\begin{align*}
    \mathbb{P}[U\,\text{is bad}] & = \mathbb{P}[t_1(U)\leqslant1]+\mathbb{P}[t_1(U)\geqslant k-1]\\
    &= \frac{k+1}{2^k}+\frac{k+1}{2^k}\\
    & = \frac{2(k+1)}{2^k},
\end{align*}where $t_1(U)$ is the number of letters of type $T_1$ in $U$. Then, clearly, \[\mathbb{P}[U\,\text{is good}]=1- \frac{2(k+1)}{2^k}.\] Since $U$ and $V$ are constructed independently, we get \[\mathbb{P}_k:=\mathbb{P}[\text{both}\,U\,\text{and}\,V\,\text{are good}]=\Big(1- \frac{2(k+1)}{2^k}\Big)^2.\]Hence $\mathbb{P}_k\longrightarrow1$ as $k\longrightarrow\infty$. Now suppose that both auxiliary words $U$ and $V$ are good, we can write

     $U=U'X'U''$ where $U'$ contains both types of letters and $X'$ is a single letter that has the same type as $X$. Then by repeated application of \thref{type}, we have \begin{align*}
        l(Uw'XV)-l(Uw'V) & =l(U'X'U''w'XV)-l(U'X'U''w'V)\\
        & \overset{\ref{com}}{=} l(U'U''X'Xw'V)-l(U'U''X'w'V)\\
        & \overset{\ref{11}}{=} 1.
    \end{align*} 
    
    Recall that from Equation \ref{lengthform}, \[\sqrt{l(Uw'XV)}\leqslant2k+1+|w'|, \sqrt{l(Uw'V)}\leqslant2k+1.\] Then \[|l(Uw'XV)-l(Uw'V)|\leqslant l(Uw'XV)+l(Uw'V)=\mathcal{O}(k^2).\]
    
    Thus if either $U$ or $V$ is bad, then the error they contribute in the calculation of $l(w'X)-l(w')=\mathbb{E}[l(Uw'XV)]-\mathbb{E}[l(Uw'V)]$ increases at most quadratically in $k$. However, \[\mathbb{P}(\text{either}\,U\,\text{or}\,V\,\text{is bad})=1-\mathbb{P}_k=1-\Big(1-\frac{2(k+1)}{2^k}\Big)^2\leqslant\frac{4(k+1)}{2^k}.\] Let $A$ be the event that both $U$ and $V$ are good. Then we obtain \begin{align*}
        \mathbb{E}[l(Uw'XV)]-\mathbb{E}[l(Uw'V)]& = \mathbb{E}[l(Uw'XV)-l(Uw'V)]\\
        & = \mathbb{E}[l(Uw'XV)-l(Uw'V)|A]\mathbb{P}(A)\\
        & +\mathbb{E}[l(Uw'XV)-l(Uw'V)|A^c]\mathbb{P}(A^c)\\
        & \leqslant 1\cdot\mathbb{P}_k+\mathcal{O}(k^2)\cdot\frac{4(k+1)}{2^k}\\
        &\overset{k\rightarrow\infty}{\longrightarrow}1.
    \end{align*} Thus $l(w'X)-l(w')=1$.
\end{proof}
Finally, we are ready to prove the main theorem.

\begin{proof}[Proof of \thref{main}]
    We will prove this by contradiction. Let us suppose that infinitely many of the groups $G_n$ do not have property (T). Then from the discussion in Section \ref{bilinear}, we get a non-trivial left-invariant positive semidefinite form on $I[G]$ where $G=\mathrm{colim}G_n$. From \thref{length} we embed the special star-shaped words isometrically into the Hilbert space $\h$ formed from $I[G]$. We identify each group element \(g\in G\) with its associated vector \(1-g\) in \(\h\).. \par
    Now recall that for distinct $i,j,k$ and $s,t\in R$ with $s\in R^\times$, $[x_{e_i-e_j}(t),x_{e_k-e_j}(s)]=1$. Such $s$ exists by hypothesis. Hence the elements $1,x_{e_i-e_j}(t),x_{e_k-e_j}(s)$, $x_{e_i-e_j}(t)x_{e_k-e_j}(s)$ form a planar square in $\h$. The line connecting 1 and $x_{e_i-e_k}(-\frac{t}{s})$ is perpendicular to this plane. Then, by Pythagoras' theorem, the distance between $x_{e_i-e_j}(t)x_{e_k-e_j}(s)$ and $x_{e_i-e_k}(-\frac{t}{s})$ is $\sqrt{3}$. But 
    \begin{align*}
        \norm{x_{e_i-e_j}(t)x_{e_k-e_j}(s)-x_{e_i-e_k}(-\frac{t}{s})}^2 & =l(x_{e_i-e_j}(t)x_{e_k-e_j}(s)x_{e_i-e_k}(\frac{t}{s}))\\
        & = l(x_{e_i-e_k}(\frac{t}{s})x_{e_k-e_j}(s))\\ &=2
     \end{align*}   
        by \thref{length}. This is a contradiction. Hence all but finitely many of the groups $G_n$ have property (T).
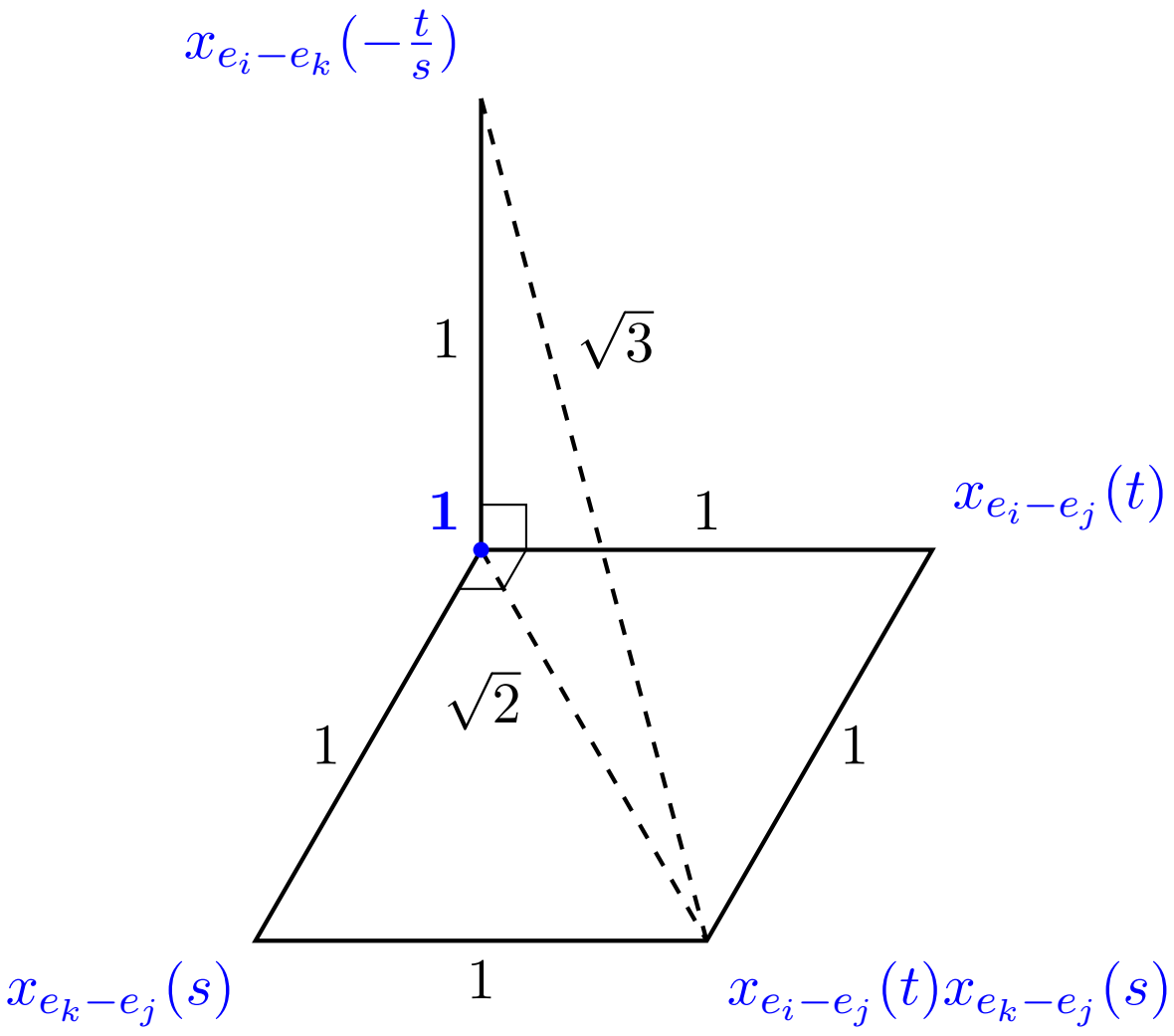
\begin{figure}[ht]
     \centering
     \begin{tikzpicture}
  \draw[thick]
        (0,0) --
        (3,0) --
        (4.5,2.5981) --
        (1.5,2.5981) --
        cycle;

       \node[above left, blue] at (1.5,2.5981)
    {$\mathbf{1}$};

\node[above right, blue] at (4.5,2.5981)
    {$x_{e_i-e_j}(t)$};

\node[below right, blue] at (3,0)
    {$x_{e_i-e_j}(t)x_{e_k-e_j}(s)$};

\node[below left, blue] at (0,0)
    {$x_{e_k-e_j}(s)$};
    \draw[thick]
    (1.5,2.5981)--(1.5,5.5981);
    \node[above left, blue] at (1.5,5.5981) {$x_{e_i-e_k}(-\frac{t}{s})$};

    \draw[dashed, thick]
    (1.5,5.5981)--(3,0);
    \draw[dashed, thick]
    (1.5,2.5981)--(3,0);

    \node[right] at (2,4) {$\sqrt{3}$};
    \node[left] at (1.9,1.6) {$\sqrt{2}$};
    \node[left] at (1.5,4) {$1$};
    \node[above] at (3,2.5981) {$1$};
    \node[right] at (3.75,1.3) {$1$};
    \node[below] at (1.5,0) {$1$};
    \node[left] at (0.7,1.3) {$1$};

     \draw[thin]
        (1.35,2.3383) --
        (1.65,2.3383) --
        (1.8,2.5981);

    \draw[thin]
        (1.5,2.8981) --
        (1.8,2.8981) --
        (1.8,2.5981);
        \fill[blue] (1.5,2.5981) circle (1.5pt);
        
     \end{tikzpicture}
     \caption{Contradiction from embeddings of special star-shaped words}
     \label{fig:placeholder2}
 \end{figure}
 \end{proof}

\bibliographystyle{alpha}
\bibliography{reference}

\bigskip
\noindent
\textsc{Mathematical Institute, University of Oxford, UK}\\
\textit{Email address:} \texttt{gargi.biswas@maths.ox.ac.uk}

\end{document}